\documentclass[11pt]{article}
\usepackage{amsmath}
\usepackage{amssymb}
\usepackage{amsthm}
\usepackage{bookmark}
\usepackage{geometry}
\usepackage{hyperref}
\newtheorem{theorem}{Theorem}
\newtheorem{corollary}[theorem]{Corollary}
\newtheorem{lemma}[theorem]{Lemma}
\newtheorem{proposition}[theorem]{Proposition}
\theoremstyle{definition}
\newtheorem{remark}[theorem]{Remark}
\DeclareMathOperator{\im}{im}
\DeclareMathOperator{\rank}{rank}
\renewcommand{\labelenumi}{\upshape(\roman{enumi})}
\renewcommand{\theenumi}\labelenumi

\title{A class of permutation polynomials involving linear maps in even characteristic}
\author{Ruikai Chen\\\small School of Mathematical Sciences, South China Normal University, Guangzhou 510631, China\\\small Email: \href{mailto:chen.rk@outlook.com}{chen.rk@outlook.com}}
\date{}

\begin{document}

\maketitle

\begin{abstract}
Let $q$ be a power of $2$, and let $A$ and $L$ be $q$-linear polynomials over $\mathbb F_{q^n}$. We study permutation polynomials of the form $A(x)+L\Big(x^{q^k+1}\Big)$. We establish several criteria for such permutation polynomials in general, and then characterize them in some specific cases. In particular, we completely classify all permutation polynomials of this form when $k=1$.

\textit{Keywords:} finite field, permutation polynomial, trace form
\end{abstract}

\section{Introduction}

Let $q$ be a power of $2$, and let $n$ and $k$ be positive integers with $n>k$. We study permutation polynomials of $\mathbb F_{q^n}$ of the form
\[A(x)+L\Big(x^{q^k+1}\Big),\]
where $A$ and $L$ are $q$-linear polynomials over $\mathbb F_{q^n}$. One motivation comes from a construction of almost perfect nonlinear (APN) functions. It is shown in \cite{budaghyan2009construction} that, for even $n$, the function $x^3+L\big(x^9\big)$ is APN on $\mathbb F_{2^n}$ whenever $x+L\big(x^3\big)$ permutes $\mathbb F_{2^n}$. This leads to the problem of determining all such $2$-linear polynomials $L$. Further conditions for $A\big(x^3\big)+L\big(x^9\big)$ polynomial to be APN are subsequently studied in \cite{villa2019apn}.

In particular, for $q=2$ and $\gcd(k,n)=1$, a permutation criterion for $A(x)+L\Big(x^{q^k+1}\Big)$ is given in \cite{budaghyan2006new}; when $L(x)=x$, it is shown in \cite{li2011ea} that this polynomial permutes $\mathbb F_{2^n}$ if and only if $n$ is odd and $A(x)=\alpha^{2^k}x+\alpha x^{2^k}$ for some $\alpha\in\mathbb F_{2^n}$. Further families for $\gcd(k,n)>1$ are constructed in \cite{gong2016permutation}. When $\gcd(k,n)>1$ and $\frac n{\gcd(k,n)}$ is odd, \cite[Proposition 12]{tian2020boomerang} gives a characterization for $A(x)+x^{q^k+1}$ to be a permutation polynomial. For even $n$ with $\gcd(k,n)=1$, \cite{li2012nonexistence} determines all permutation polynomials of the form $x+L\Big(x^{2^k+1}\Big)$ with $\rank L\le2$. In the case $k=1$ and $L$ is the trace map of $\mathbb F_{q^n}/\mathbb F_q$, \cite{chen2025permutation} characterizes those permutation polynomials of $\mathbb F_{q^n}$, where, more generally, $A$ is allowed to be $2$-linear.

The polynomials of interest belong to the family of polynomials of the form
\[\sum_ia_ix^{q^i}+\sum_{i,j}b_{ij}x^{q^i+q^j}\]
with coefficients in $\mathbb F_{q^n}$. For more such permutation polynomials in characteristic $2$, see, e.g., \cite{blokhuis2001permutations,charpin2011polynomials,tu2014several,chen2026general}.

In this paper, we undertake a systematic study of permutation polynomials of the form $A(x)+L\Big(x^{q^k+1}\Big)$. In Section \ref{general}, we give several criteria for the permutation polynomials in question for arbitrary $k$, describing them in terms of the $\mathbb F_q$-linear structures associated with $A$ and $L$. In Section \ref{explicit}, we further characterize those permutation polynomials under prescribed conditions on $\ker A$ or $\rank L$. Finally, in Section \ref{complete}, we completely determine all such permutation polynomials when $k=1$. This will resolve the problem raised in \cite{budaghyan2009construction} in a more general setting.

\section{Preliminaries}

In this section, we introduce some preliminaries and notation used throughout. Consider $\mathbb F_{q^n}$ as a vector space over $\mathbb F_q$. All vector spaces, dimensions, ranks, etc. are taken over $\mathbb F_q$ unless otherwise specified. For a divisor $m$ of $n$, write $\mathrm{Tr}_m=\mathrm{Tr}_{\mathbb F_{q^n}/\mathbb F_{q^m}}$ and $\mathrm{Tr}=\mathrm{Tr}_1$. The trace form of $\mathbb F_{q^n}/\mathbb F_q$ is the nondegenerate symmetric bilinear form that maps $(u,v)$ to $\mathrm{Tr}(uv)$ for $u,v\in\mathbb F_{q^n}$. For a subspace $U$ of $\mathbb F_{q^n}$, the orthogonal complement of $U$ is defined as
\[U^\perp=\{v\in\mathbb F_{q^n}\mid\mathrm{Tr}(uv)=0\text{ for every }u\in U\}.\]
It is easy to see that $(\ker\mathrm{Tr}_m)^\perp=\mathbb F_{q^m}$.

Consider the polynomial ring $\mathbb F_{q^n}[x]$. Every $\mathbb F_q$-linear endomorphism $L$ of $\mathbb F_{q^n}$ is represented uniquely by a $q$-linear polynomial written as
\[L(x)=\sum_{i=0}^{n-1}a_ix^{q^i}\]
with $a_i\in\mathbb F_{q^n}$, and $L$ is identified with this polynomial. Identities between polynomials over $\mathbb F_{q^n}$ are understood modulo $x^{q^n}-x$, so we may write $x^{q^n}=x$ by abuse of notation, unless we explicitly work in the polynomial ring (e.g., in the proof of Theorem \ref{subspace}).

The adjoint $L'$ of $L$ with respect to the trace form is the unique $\mathbb F_q$-linear endomorphism satisfying
\[\mathrm{Tr}(L(u)v)=\mathrm{Tr}(uL'(v))\]
for all $u,v\in\mathbb F_{q^n}$, written as
\[L'(x)=a_0x+\sum_{i=1}^{n-1}(a_ix)^{q^{n-i}}.\]
In particular, we have $\im L'=(\ker L)^\perp$.

For $\mathbb F_q$-linear endomorphisms $A$ and $L$ of $\mathbb F_{q^n}$, consider
\[f_{A,L}(x)=A(x)+L(x^e),\]
where $e=q^k+1$. Since
\[x^{q^k+1}=\Big(x^{q^{n-k}+1}\Big)^{q^k}\]
on $\mathbb F_{q^n}$, we may assume $0<2k\le n$. Let $d=\gcd(k,n)$. For even $q$, we have
\[\gcd\big(q^k+1,q^n-1\big)=\begin{cases}q^d+1&\text{if }\frac nd\text{ is even},\\1&\text{if }\frac nd\text{ is odd}.\end{cases}\]
The $\mathbb F_q$-linear endomorphism given by the binomial $x+x^{q^k}$ has kernel $\mathbb F_{q^d}$ and image $\ker\mathrm{Tr}_d$.

Finally, define a subspace $\mathcal W_{A,L}$ of $\mathbb F_{q^n}$ as $A^{-1}(\im L)$. Then $A(\mathcal W_{A,L})=\im A\cap\im L$ and the restriction of $A$ to $\mathcal W_{A,L}$ has kernel $\ker A$.

\section{General criteria for the permutation polynomials}\label{general}

First of all, we present a simple characterization for $f_{A,L}$ to be a permutation polynomial.

\begin{theorem}\label{condition1}
The polynomial $f_{A,L}$ is a permutation polynomial of $\mathbb F_{q^n}$ if and only if
\[A(u)+L(u^e)\notin L(u^e\ker\mathrm{Tr}_d)\]
for every nonzero $u\in\mathcal W_{A,L}$.
\end{theorem}
\begin{proof}
For $u\in\mathbb F_{q^n}^*$ and $v\in\mathbb F_{q^n}$, we have
\[f_{A,L}(u+uv)+f_{A,L}(uv)=A(u)+L(u^e)+L\Big(u^e\Big(v+v^{q^k}\Big)\Big).\]
The set consisting of $v+v^{q^k}$ for all $v\in\mathbb F_{q^n}$ is exactly $\ker\mathrm{Tr}_d$. Then $f_{A,L}$ is injective if and only if
\[A(u)+L(u^e)\notin L(u^e\ker\mathrm{Tr}_d)\]
for every $u\in\mathbb F_{q^n}^*$. Furthermore, only those nonzero elements $u$ of $\mathcal W_{A,L}$ need to be considered.
\end{proof}

\begin{corollary}\label{necessity}
If $\frac nd$ is even and $\operatorname{null}A>0$, then $f_{A,L}$ is not a permutation polynomial of $\mathbb F_{q^n}$.
\end{corollary}
\begin{proof}
Let $u$ be a nonzero element of $\ker A$. Then $u\in\mathcal W_{A,L}$. Since $n/d$ is even, we have $\mathrm{Tr}_d(1)=0$, and thus
\[A(u)+L(u^e)=L(u^e)\in L\Big(u^e\ker\mathrm{Tr}_d\Big).\]
The result follows from Theorem \ref{condition1}.
\end{proof}

\begin{remark}
When $q=2$ and $\gcd(k,n)=1$, Theorem \ref{condition1} and Corollary \ref{necessity} recover the criteria established in \cite{budaghyan2006new}.
\end{remark}

\begin{proposition}\label{dimension}
If $f_{A,L}$ is a permutation polynomial of $\mathbb F_{q^n}$, then
\begin{itemize}
\item $\im A+\im L=\mathbb F_{q^n}$,
\item $\dim(\im A\cap\im L)=\rank L-\operatorname{null}A$, and
\item $\dim\mathcal W_{A,L}=\rank L$.
\end{itemize}
\end{proposition}
\begin{proof}
The surjectivity of $f_{A,L}$ gives $\im A+\im L=\mathbb F_{q^n}$, and
\[\dim(\im A\cap\im L)=\rank A+\rank L-n=\rank L-\operatorname{null}A.\]
The restriction of $A$ to $\mathcal W_{A,L}$ has image $\im A\cap\im L$ with kernel $\ker A$, so
\[\dim\mathcal W_{A,L}=\operatorname{null}A+\dim(\im A\cap\im L)=\rank L,\]
as desired.
\end{proof}

We now use the trace form of $\mathbb F_{q^n}/\mathbb F_q$ to give another criterion involving $\im L'$. For $u\in\mathcal W_{A,L}$, choose $\gamma_u$ such that $L(\gamma_u)=A(u)$, and define
\[\mathcal B_{A,L}(u,v)=\mathrm{Tr}(\gamma_uv)\]
for $v\in\im L'$. This is well-defined since $\im L'=(\ker L)^\perp$. The map $u\mapsto\gamma_u+\ker L$ for $u\in\mathcal W_{A,L}$ is $\mathbb F_q$-linear, so $\mathcal B_{A,L}$ is an $\mathbb F_q$-bilinear map from $\mathcal W_{A,L}\times\im L'$ to $\mathbb F_q$. Moreover, $\mathcal B_{A,L}(u,v)=0$ for every $v\in\im L'$ if and only if $\gamma_u\in(\im L')^\perp$, or equivalently $u\in\ker A$. Then the left radical of $\mathcal B_{A,L}$ is $\ker A$.

\begin{theorem}\label{condition2}
The polynomial $f_{A,L}$ is a permutation polynomial of $\mathbb F_{q^n}$ if and only if, for every nonzero $u\in\mathcal W_{A,L}$, there exists $\delta\in\mathbb F_{q^d}^*$ satisfying
\begin{itemize}
\item $\delta u^{-e}\in\im L'$, and
\item $\mathcal B_{A,L}(u,\delta u^{-e})\ne\mathrm{Tr}(\delta)$.
\end{itemize}
\end{theorem}
\begin{proof}
For $u\in\mathcal W_{A,L}$, there exists $\gamma_u\in\mathbb F_{q^n}$ such that $A(u)=L(\gamma_u)$. By Theorem \ref{condition1}, $f_{A,L}$ permutes $\mathbb F_{q^n}$ if and only if
\begin{equation}\label{gamma_u}\gamma_u+u^e\notin u^e\ker\mathrm{Tr}_d+\ker L\end{equation}
for every nonzero $u\in\mathcal W_{A,L}$. Since
\[\Big(u^e\ker\mathrm{Tr}_d+\ker L\Big)^\perp=u^{-e}\mathbb F_{q^d}\cap\im L',\]
\eqref{gamma_u} is equivalent to the existence of $\delta\in\mathbb F_{q^d}$ such that $\delta u^{-e}\in\im L'$ and
\[\mathrm{Tr}(\delta u^{-e}(\gamma_u+u^e))\ne0;\]
that is, $\mathcal B_{A,L}(u,\delta u^{-e})\ne\mathrm{Tr}(\delta)$. Here, $\delta$ is necessarily nonzero.
\end{proof}

If $f_{A,L}$ permutes $\mathbb F_{q^n}$, then $\rank L\ge\operatorname{null}A$ by Proposition \ref{dimension}; in the case of equality, the map $\mathcal B_{A,L}$ becomes trivial, which simplifies the problem.

\begin{proposition}\label{minimal_rank}
Suppose $\rank L=\operatorname{null}A$. Then $f_{A,L}$ is a permutation polynomial of $\mathbb F_{q^n}$ if and only if $\im A$ and $\im L$ are complementary in $\mathbb F_{q^n}$, and, for every nonzero $u\in\ker A$, there exists $\delta\in\mathbb F_{q^d}$ such that $\delta u^{-e}\in\im L'$ and $\mathrm{Tr}(\delta)\ne0$.
\end{proposition}
\begin{proof}
If $f_{A,L}$ permutes $\mathbb F_{q^n}$, then
\[\dim(\mathcal W_{A,L}/\ker A)=\dim(\im A\cap\im L)=\rank L-\operatorname{null}A=0\]
by Proposition \ref{dimension}. If $\im A$ and $\im L$ are complementary in $\mathbb F_{q^n}$, then $\mathcal W_{A,L}=\ker A$, and thus $\mathcal B_{A,L}$ is identically zero. The result then follows from Theorem \ref{condition2}.
\end{proof}

Next, we fix $A$ and prescribe the rank of $L$. The following lemma describes those $\mathbb F_q$-bilinear maps of the form $\mathcal B_{A,L}$ for some $L$.

\begin{lemma}\label{realization}
With $A$ fixed, let $U$ and $V$ be subspaces of $\mathbb F_{q^n}$ of the same dimension. Let $B$ be an $\mathbb F_q$-bilinear map from $U\times V$ to $\mathbb F_q$ with left radical $\ker A$. Then there exists an $\mathbb F_q$-linear endomorphism $L$ of $\mathbb F_{q^n}$ such that $A^{-1}(\im L)=U$, $\im L'=V$, and $\mathcal B_{A,L}=B$.
\end{lemma}
\begin{proof}
Define an $\mathbb F_q$-linear map $\varphi$ from $A(U)$ to the dual space $V^\vee$ of $V$ by setting
\[\varphi(A(u))(v)=B(u,v)\]
for all $u\in U$ and $v\in V$; this is well-defined since the left radical of $B$ is $\ker A$, and clearly $\varphi$ is injective. Take a complement of $\im A$ in $\mathbb F_{q^n}$ and let $W$ be the direct sum of this subspace and $A(U)$, which satisfies
\[\dim W=n-\rank A+\dim A(U)=n-\rank A+\dim U-\dim(\ker A\cap U)=\dim U,\]
and $W\cap\im A=A(U)$. As $\dim W=\dim V^\vee$, extend the embedding $\varphi$ to an $\mathbb F_q$-linear isomorphism from $W$ to $V^\vee$ (still denoted by $\varphi$).

Define $\psi$ as the $\mathbb F_q$-linear isomorphism from $\mathbb F_{q^n}/V^\perp$ to $V^\vee$ satisfying
\[\psi\big(u+V^\perp\big)(v)=\mathrm{Tr}(uv)\]
for all $u\in\mathbb F_{q^n}$ and $v\in V$. Now, let $L(u)=\big(\varphi^{-1}\circ\psi\big)\big(u+V^\perp\big)$ for $u\in\mathbb F_{q^n}$. Then $L$ is an $\mathbb F_q$-linear endomorphism of $\mathbb F_{q^n}$ with kernel $V^\perp$ and image $W$. Therefore,
\[A^{-1}(\im L)=A^{-1}(W)=A^{-1}(W\cap\im A)=A^{-1}(A(U))=U+\ker A=U,\]
and $\im L'=(\ker L)^\perp=V$. For $u\in U$, there exists $\gamma_u\in\mathbb F_{q^n}$ with
\[A(u)=L(\gamma_u)=\big(\varphi^{-1}\circ\psi\big)\big(\gamma_u+V^\perp\big),\]
which implies $\varphi(A(u))=\psi\big(\gamma_u+V^\perp\big)$. It turns out that
\[\mathcal B_{A,L}(u,v)=\mathrm{Tr}(\gamma_uv)=\psi\Big(\gamma_u+V^\perp\Big)(v)=\varphi(A(u))(v)=B(u,v)\]
for all $u\in U$ and $v\in V$.
\end{proof}

\begin{corollary}
With $A$ fixed, there exists an $\mathbb F_q$-linear endomorphism $L$ of $\mathbb F_{q^n}$ of rank $r$ such that $f_{A,L}$ is a permutation polynomial of $\mathbb F_{q^n}$ if and only if there exist $r$-dimensional subspaces $U$ and $V$ of $\mathbb F_{q^n}$ together with an $\mathbb F_q$-bilinear map $B$ from $U\times V$ to $\mathbb F_q$ whose left radical is $\ker A$, and, for every nonzero $u\in U$, there exists $\delta\in\mathbb F_{q^d}^*$ satisfying
\begin{itemize}
\item $\delta u^{-e}\in V$, and
\item $B(u,\delta u^{-e})\ne\mathrm{Tr}(\delta)$.
\end{itemize}
\end{corollary}
\begin{proof}
Note that the left radical of $\mathcal B_{A,L}$ is $\ker A$. The result follows directly from Lemma \ref{realization} and Theorem \ref{condition2}.
\end{proof}

Suppose $\gcd(k,n)=1$. In this case, we express the conditions in Theorem \ref{condition2} more explicitly. Define a map $\pi$ on $\mathbb F_{q^n}$ by
\[\pi(u)=\begin{cases}0&\text{if }u=0,\\u^{-e}&\text{if }u\in\mathbb F_{q^n}^*.\end{cases}\]

\begin{theorem}\label{condition_d1}
Suppose $\gcd(k,n)=1$. The polynomial $f_{A,L}$ is a permutation polynomial of $\mathbb F_{q^n}$ if and only if $\pi(\mathcal W_{A,L})=\im L'$ and
\[\begin{cases}\mathcal B_{A,L}(u,u^{-e})\ne0&\text{when }n\text{ is even,}\\\mathcal B_{A,L}(u,u^{-e})=0&\text{when }n\text{ is odd,}\end{cases}\]
for every nonzero $u\in\mathcal W_{A,L}$.
\end{theorem}
\begin{proof}
By Theorem \ref{condition2}, a simple investigation shows that the polynomial $f_{A,L}$ permutes $\mathbb F_{q^n}$ if and only if $u^{-e}\in\im L'$ and $\mathcal B_{A,L}(u,u^{-e})\ne\mathrm{Tr}(1)$ for every nonzero $u\in\mathcal W_{A,L}$. When $n$ is odd, if $\mathcal B_{A,L}(u,u^{-e})=c$ for some $c\in\mathbb F_q^*$, then $cu\in\mathcal W_{A,L}$ and
\[\mathcal B_{A,L}(cu,(cu)^{-e})=c^{-1}\mathcal B_{A,L}(u,u^{-e})=1.\]
Hence, in this case it is necessary that $\mathcal B_{A,L}(u,u^{-e})=0$ for every nonzero $u\in\mathcal W_{A,L}$.

Assume that $f_{A,L}$ permutes $\mathbb F_{q^n}$. Since $\pi(\mathcal W_{A,L})\subseteq\im L'$ and $\dim\mathcal W_{A,L}=\dim\im L'$ by Proposition \ref{dimension}, it remains to prove that $\pi$ is injective on $\mathcal W_{A,L}$. This holds when $n$ is odd as $\gcd(e,q^n-1)=1$. Suppose now that $n$ is even and $\pi(u)=\pi(v)$ for some distinct nonzero elements $u$ and $v$ in $\mathcal W_{A,L}$. Since $\gcd(e,q^n-1)=q+1$, we have $\big(u^{-1}v\big)^{q+1}=1$ and $u^{-1}v\in\mathbb F_{q^2}\setminus\mathbb F_q$. Moreover, both $u$ and $u\big(u^{-1}v\big)$ belong to $\mathcal W_{A,L}$, so $u\mathbb F_{q^2}\subseteq\mathcal W_{A,L}$. There must be a nonzero element $t$ of $\mathbb F_{q^2}$ satisfying $\mathcal B_{A,L}(ut,u^{-e})=0$, because any $\mathbb F_q$-linear map from $\mathbb F_{q^2}$ to $\mathbb F_q$ has nonzero kernel. Note that $t^e=t^{q+1}\in\mathbb F_q^*$, and then
\[\mathcal B_{A,L}(ut,(ut)^{-e})=t^{-e}\mathcal B_{A,L}(ut,u^{-e})=0,\]
a contradiction. Therefore, $\pi$ is indeed injective on $\mathcal W_{A,L}$.
\end{proof}

\begin{corollary}\label{existence_d1}
Suppose $\gcd(k,n)=1$. With $A$ fixed, there exists an $\mathbb F_q$-linear endomorphism $L$ of $\mathbb F_{q^n}$ of rank $r$ such that $f_{A,L}$ is a permutation polynomial of $\mathbb F_{q^n}$ if and only if there exists an $r$-dimensional subspace $U$ of $\mathbb F_{q^n}$ such that $\pi(U)$ is also an $r$-dimensional subspace, together with an $\mathbb F_q$-bilinear map $B$ from $U\times\pi(U)$ to $\mathbb F_q$ whose left radical is $\ker A$, and
\[\begin{cases}B(u,u^{-e})\ne0&\text{when }n\text{ is even,}\\B(u,u^{-e})=0&\text{when }n\text{ is odd,}\end{cases}\]
for every nonzero $u\in U$.
\end{corollary}
\begin{proof}
This is an immediate consequence of Lemma \ref{realization} and Theorem \ref{condition_d1}.
\end{proof}

This leads to the problem of determining those $r$-dimensional subspaces $U$ of $\mathbb F_{q^n}$ for which $\pi(U)$ is also an $r$-dimensional subspace. Here are some examples.

\begin{proposition}\label{example}
For an $r$-dimensional subspace $U$ of $\mathbb F_{q^n}$, $\pi(U)$ is also an $r$-dimensional subspace if either
\begin{enumerate}
\item $3$ divides $n$ but not $k$, and $U=\lambda\ker\mathrm{Tr}_{\mathbb F_{q^3}/\mathbb F_q}$ for some $\lambda\in\mathbb F_{q^n}^*$, or
\item $r$ divides $n$ with $\frac r{\gcd(k,r)}$ odd, and $U=\lambda\mathbb F_{q^r}$ for some $\lambda\in\mathbb F_{q^n}^*$.
\end{enumerate}
\end{proposition}
\begin{proof}
Under the first condition, for every nonzero $u\in\ker\mathrm{Tr}_{\mathbb F_{q^3}/\mathbb F_q}$, one has
\[u^{-(q^k+1)}=\frac{u^{q^{2k}}}{u^{q^{2k}+q^k+1}}\in\ker\mathrm{Tr}_{\mathbb F_{q^3}/\mathbb F_q},\]
where $u^{q^{2k}+q^k+1}=u^{q^2+q+1}\in\mathbb F_q^*$ as $\gcd(k,3)=1$. Consequently, the map $\pi$ is a permutation of $\ker\mathrm{Tr}_{\mathbb F_{q^3}/\mathbb F_q}$ with $\gcd\big(e,q^3-1\big)=\gcd\big(q^k+1,q^3-1\big)=1$. Clearly, it maps $U$ onto $\lambda^{-e}\ker\mathrm{Tr}_{\mathbb F_{q^3}/\mathbb F_q}$.

For the second case, as $\gcd(e,q^r-1)=1$, we find that $\pi(U)$ is exactly $\lambda^{-e}\mathbb F_{q^r}$, an $r$-dimensional subspace of $\mathbb F_{q^n}$.
\end{proof}

\begin{proposition}\label{condition_odd}
Suppose that $n$ is odd and $\gcd(k,n)=1$. If $f_{A,L}$ is a permutation polynomial of $\mathbb F_{q^n}$, then $\rank L\ne\operatorname{null}A+1$.
\end{proposition}
\begin{proof}
Let $r=\rank L$. Assume that $f_{A,L}$ is a permutation polynomial of $\mathbb F_{q^n}$ and $r=\operatorname{null}A+1$. Since $\dim\mathcal W_{A,L}=r$ and the left radical of $\mathcal B_{A,L}$ is $\ker A$ and has dimension $r-1$, the linear forms $\mathcal B_{A,L}(u,\cdot)$ of $\im L'$ over $\mathbb F_q$ for all $u\in\mathcal W_{A,L}$ form a $1$-dimensional vector space. Consequently, all nonzero linear forms $\mathcal B_{A,L}(u,\cdot)$ for $u\in\mathcal W_{A,L}\setminus\ker A$ have the same kernel $H$. By Theorem \ref{condition_d1}, $u^{-e}$ lies in $H$ for every $u\in\mathcal W_{A,L}\setminus\ker A$. These give $q^r-q^{r-1}$ distinct nonzero elements of $H$ as $\gcd(e,q^n-1)=1$, but $\dim H=r-1$, a contradiction.
\end{proof}

\section{Explicit characterizations in some special cases}\label{explicit}

Given Theorem \ref{condition_d1}, Proposition \ref{example} suggests taking $\mathcal W_{A,L}$ to be $\ker\mathrm{Tr}_{\mathbb F_{q^3}/\mathbb F_q}$ or a subfield of $\mathbb F_{q^n}$ up to multiplication by a constant. We consider both choices for arbitrary $d=\gcd(k,n)$, beginning with the case $\rank L=1$, where $\dim\mathcal W_{A,L}=1$ and $\operatorname{null}A\le1$ for $f_{A,L}$ to be a permutation polynomial of $\mathbb F_{q^n}$ by Proposition \ref{dimension}. In the following theorem, we characterize all such permutation polynomials, generalizing the result of \cite[Corollary 2]{li2012nonexistence}.

\begin{theorem}\label{rank_1}
Suppose $\rank L=1$ and write $L(x)=\alpha\mathrm{Tr}(\beta x)$ for some $\alpha,\beta\in\mathbb F_{q^n}^*$. Then $f_{A,L}$ is a permutation polynomial of $\mathbb F_{q^n}$ if and only if one of the following conditions holds:
\begin{enumerate}
\item $\operatorname{null}A=0$, $\beta A^{-1}(\alpha)^e\in\mathbb F_{q^d}$, and $\mathrm{Tr}\big(\beta A^{-1}(\alpha)^e\big)=0$;
\item $\ker A=\lambda\mathbb F_q$ for some $\lambda\in\mathbb F_{q^n}^*$, $\alpha\notin\im A$, $\beta\lambda^e\in\mathbb F_{q^d}$, and $\mathrm{Tr}(\beta\lambda^e)\ne0$.
\end{enumerate}
\end{theorem}
\begin{proof}
For every nonzero $u\in\mathcal W_{A,L}$, the subspace $L(u^e\ker\mathrm{Tr}_d)$ is either zero or $\im L$, where $\im L=\alpha\mathbb F_q$. It is zero if and only if $\beta u^e\in\mathbb F_{q^d}$ since $(\ker\mathrm{Tr}_d)^\perp=\mathbb F_{q^d}$. Otherwise, $A(u)+L(u^e)\in\im L$ and the condition in Theorem \ref{condition1} fails to hold. Accordingly, $f_{A,L}$ permutes $\mathbb F_{q^n}$ if and only if $\beta u^e\in\mathbb F_{q^d}$ and $A(u)+\alpha\mathrm{Tr}(\beta u^e)\ne0$ for every nonzero $u\in\mathcal W_{A,L}$.

Suppose that $\operatorname{null}A=0$. Then $\mathcal W_{A,L}=A^{-1}(\alpha)\mathbb F_q$. With $u=A^{-1}(\alpha)t$ for $t\in\mathbb F_q^*$, we have
\[A(u)+\alpha\mathrm{Tr}(\beta u^e)=\alpha t+\alpha t^2\mathrm{Tr}\big(\beta A^{-1}(\alpha)^e\big).\]
This is nonzero for every $t\in\mathbb F_q^*$ if and only if $\mathrm{Tr}\big(\beta A^{-1}(\alpha)^e\big)=0$.

Suppose that $\operatorname{null}A=1$. It is necessary that $\alpha\notin\im A$ for $\im A+\im L=\mathbb F_{q^n}$. In this case, $\mathcal W_{A,L}=\ker A=\lambda\mathbb F_q$ for some $\lambda\in\mathbb F_{q^n}^*$, and, with $u=\lambda t$ for $t\in\mathbb F_q^*$,
\[A(u)+\alpha\mathrm{Tr}(\beta u^e)=\alpha t^2\mathrm{Tr}(\beta\lambda^e).\]
The result then follows.
\end{proof}

In what follows, denote by $T$ the trace map of $\mathbb F_{q^3}/\mathbb F_q$.

\begin{lemma}
Every $\mathbb F_q$-linear endomorphism of $\ker T$ is uniquely represented by $P(x)=\alpha x+\beta x^q$ for some $\alpha,\beta\in\mathbb F_{q^3}$ with $\alpha^q+\beta\in\mathbb F_q$. In addition,
\begin{itemize}
\item $P$ is an automorphism if and only if $\alpha^2+\alpha T(\beta)+\beta^{q+1}\ne0$,
\item $P$ is scalar if and only if $\beta=0$, and
\item $P$ has no eigenvalues in $\mathbb F_q$ if and only if $T(\beta)\ne0$ and $\mathrm{Tr}_{\mathbb F_q/\mathbb F_2}\big(T\big(\beta^{q+1}\big)T(\beta)^{-2}\big)=1$.
\end{itemize}
\end{lemma}
\begin{proof}
Every $\mathbb F_q$-linear map from $\ker T$ to $\mathbb F_{q^3}$ has a unique expression $\alpha x+\beta x^q$ for some $\alpha,\beta\in\mathbb F_{q^3}$, as $x+x^q+x^{q^2}$ has the least degree among the nonzero polynomials over $\mathbb F_{q^3}$ vanishing on $\ker T$. Its image lies in $\ker T$ if and only if
\[T((\alpha^q+\beta)u^q)=T(\alpha u+\beta u^q)=0\]
for every $u\in\ker T$; that is, $\alpha^q+\beta\in\mathbb F_q$. This also gives the criterion for $P$ to be scalar.

A direct calculation gives
\[\begin{split}(P\circ P)(u)&=\alpha^2u+(\alpha+\alpha^q)\beta u^q+\beta^{q+1}u^{q^2}\\&=\big(\alpha^2+\beta^{q+1}\big)u+(\alpha+\alpha^q+\beta^q)\beta u^q\\&=\big(\alpha^2+\beta^{q+1}\big)u+\Big((\alpha^q+\beta)+(\alpha^q+\beta)^{q^2}+T(\beta)\Big)\beta u^q\\&=T(\beta)P(u)+\big(\alpha^2+\alpha T(\beta)+\beta^{q+1}\big)u\end{split}\]
for every $u\in\ker T$. If $\beta=0$, then the remaining assertions follow immediately. Suppose now that $\beta\ne0$, in which case $P$ is not scalar and the characteristic polynomial of $P$ is given by
\[x^2+T(\beta)x+C,\]
where
\[C=\alpha^2+\alpha T(\beta)+\beta^{q+1}=(\alpha^q+\beta)^{2q^2}+(\alpha^q+\beta)^{q^2}T(\beta)+T\big(\beta^{q+1}\big)\in\mathbb F_q.\]
Hence, $P$ is an automorphism if and only if the constant term $C$ is nonzero. Moreover, the polynomial is irreducible over $\mathbb F_q$ if and only if $T(\beta)\ne0$ and $\mathrm{Tr}_{\mathbb F_q/\mathbb F_2}\big(CT(\beta)^{-2}\big)=1$, in which case
\[\frac C{T(\beta)^2}=\bigg(\frac{\alpha^q+\beta}{T(\beta)}\bigg)^2+\frac{\alpha^q+\beta}{T(\beta)}+\frac{T(\beta^{q+1})}{T(\beta)^2},\]
as desired.
\end{proof}

When $A$ is invertible, composing $f_{A,L}$ on the left with $A^{-1}$ yields $x+\big(A^{-1}\circ L\big)(x^e)$, so it is viable to set $A(x)=x$ without loss of generality. In the following theorem, we have $\mathcal W_{A,L}=\im L=\lambda\ker T$ and $\im L'=\lambda^{-e}\ker T$ for some $\lambda\in\mathbb F_{q^n}^*$.

\begin{theorem}\label{rank_2}
Suppose that $3$ divides $n$ but not $k$. Let $P(x)=\alpha x+\beta x^q$ as in the preceding lemma that induces an $\mathbb F_q$-linear automorphism of $\ker T$. Let
\[A(x)=x\quad\text{and}\quad L(x)=\lambda P\Big(\mathrm{Tr}_3(\lambda^{-e}x)+\mathrm{Tr}_3(\lambda^{-e}x)^{q^{2k}}\Big)\]
for some $\lambda\in\mathbb F_{q^n}^*$. Then $f_{A,L}$ is a permutation polynomial of $\mathbb F_{q^n}$ if and only if one of the following conditions holds:
\begin{itemize}
\item $n$ is even, $T(\beta)\ne0$, and $\mathrm{Tr}_{\mathbb F_q/\mathbb F_2}\big(T\big(\beta^{q+1}\big)T(\beta)^{-2}\big)=1$;
\item $n$ is odd and $\beta=0$.
\end{itemize}
\end{theorem}
\begin{proof}
Note that $\im L=\lambda\ker T$ and $\ker L$ consists of those elements $v$ of $\mathbb F_{q^n}$ such that $\mathrm{Tr}_3(\lambda^{-e}v)\in\mathbb F_q$, so that, for every $u\in\ker T$,
\[\mathrm{Tr}(\lambda^{-e}uv)=T(u\mathrm{Tr}_3(\lambda^{-e}v))=T(u)\mathrm{Tr}_3(\lambda^{-e}v)=0.\]
It follows that $\lambda^{-e}\ker T\subseteq(\ker L)^\perp$; in fact, one has
\[\im L'=(\ker L)^\perp=\lambda^{-e}\ker T\]
by comparing the dimensions.

We have seen that $u^{-e}\in\ker T$ for every nonzero $u\in\ker T$. Hence, $\delta(\lambda u)^{-e}\in\lambda^{-e}\ker T$ for $\delta\in\mathbb F_{q^d}$ if and only if $\delta\in\mathbb F_q$, since $\mathbb F_{q^3}\cap\mathbb F_{q^d}=\mathbb F_q$. Theorem \ref{condition2} asserts that $f_{A,L}$ permutes $\mathbb F_{q^n}$ if and only if
\[\mathcal B_{A,L}(\lambda u,(\lambda u)^{-e})\ne\mathrm{Tr}(1)\]
for every nonzero $u\in \ker T$; that is, by the same argument in the proof of Theorem \ref{condition_d1},
\[\begin{cases}\mathcal B_{A,L}(\lambda u,(\lambda u)^{-e})\ne0&\text{when }n\text{ is even,}\\\mathcal B_{A,L}(\lambda u,(\lambda u)^{-e})=0&\text{when }n\text{ is odd,}\end{cases}\]
for every nonzero $u\in\ker T$.

Take $\gamma\in\mathbb F_{q^n}$ with $L(\gamma)=\lambda u$ and let $\tau=\mathrm{Tr}_3(\gamma\lambda^{-e})$. Then
\[\lambda P\Big(\tau+\tau^{q^{2k}}\Big)=L(\gamma)=\lambda u,\]
and
\[P^{-1}(u)^{q^{2k}}=\tau^{q^{2k}}+\tau^{q^{4k}}=\tau+T(\tau).\]
Consequently,
\[\mathcal B_{A,L}(\lambda u,(\lambda u)^{-e})=\mathrm{Tr}(\gamma(\lambda u)^{-e})=T(\tau u^{-e})=\frac{T\Big(\tau u^{q^{2k}}\Big)}{u^{q^{2k}+q^k+1}}=\frac{T\big(P^{-1}(u)u\big)}{u^{q^2+q+1}}.\]
With respect to the trace form of $\mathbb F_{q^3}/\mathbb F_q$, the orthogonal complement of $u\mathbb F_q$ is spanned by $1$ and $u$, where $1\notin\ker T$, so $T\big(P^{-1}(u)u\big)=0$ if and only if $P^{-1}(u)\in u\mathbb F_q$. The preceding lemma gives the stated conditions.
\end{proof}

Next, consider the case $\operatorname{null}A=\rank L$, where necessarily $\mathcal W_{A,L}=\ker A$. The following lemma allows us to characterize $A$ with $\ker A$ prescribed.

\begin{lemma}\label{kernel}
Let $\varphi$ and $\psi$ be $\mathbb F_q$-linear endomorphisms of $\mathbb F_{q^n}$. Then $\ker\varphi\subseteq\ker\psi$ if and only if there exists an $\mathbb F_q$-linear map $\ell$ from $\im\varphi$ to $\im\psi$ such that $\psi=\ell\circ\varphi$. In this case, if their kernels are equal, then $\ell$ can be extended to an automorphism of $\mathbb F_{q^n}$.
\end{lemma}
\begin{proof}
If $\ker\varphi\subseteq\ker\psi$, then let $\ell$ be the composition given by 
\[\im\varphi\longrightarrow\mathbb F_{q^n}/\ker\varphi\longrightarrow\mathbb F_{q^n}/\ker\psi\longrightarrow\im\psi,\]
where the first and the last maps are the canonical isomorphisms, and the middle one is the canonical quotient map. The remaining statements are now straightforward.
\end{proof}

\begin{lemma}\label{trace_intersection}
Let $D$ and $E$ be intermediate fields of $\mathbb F_{q^n}/\mathbb F_q$ with $M=D\cap E$. Let $U$ be an $M$-linear subspace of $E$ with $\dim_MU\ge2$, and $V$ be an $\mathbb F_q$-linear subspace of $\mathbb F_{q^n}$ with $\dim_{\mathbb F_q}U=\dim_{\mathbb F_q}V$. Then the following conditions are equivalent:
\begin{enumerate}
\item for every nonzero $u\in U$, there exists $\delta\in D$ such that $\delta u\in V$ and $\mathrm{Tr}_{D/\mathbb F_q}(\delta)\ne0$;
\item $V=\lambda U$ for some $\lambda\in D$ with $\mathrm{Tr}_{D/M}(\lambda)=1$.
\end{enumerate}
\end{lemma}
\begin{proof}
The restriction of $\mathrm{Tr}_{DE/E}$ to $D$ is equal to $\mathrm{Tr}_{D/M}$, because the conjugates of an element of $D$ over $M$ coincide with its conjugates in $DE$ over $E$.

Suppose the first condition holds. Fix a nonzero $u\in U$ and define $W_u$ as the set of $\delta\in D$ such that $\delta u\in V$. We claim that $\mathrm{Tr}_{D/M}(W_u)=M$. Indeed, if $\mathrm{Tr}_{D/M}(W_u)$ were a proper subspace of $M$, then there would exist some $a\in M^*$ such that
\[\mathrm{Tr}_{D/\mathbb F_q}(a\mu)=\mathrm{Tr}_{M/\mathbb F_q}(a\mathrm{Tr}_{D/M}(\mu))=0\]
for every $\mu\in W_u$. On the other hand, for $a^{-1}u$, there exists $\delta\in D$ with $\delta a^{-1}u\in V$ and $\mathrm{Tr}_{D/\mathbb F_q}(\delta)\ne0$, so that $a^{-1}\delta\in W_u$ and $\mathrm{Tr}_{D/\mathbb F_q}\big(a\big(a^{-1}\delta\big)\big)\ne0$. This proves the claim.

We may choose $\mu\in W_u$ with $\mathrm{Tr}_{D/M}(\mu)=1$. Then $\mu u\in V\cap DE$ and
\begin{equation}\label{DE}\mathrm{Tr}_{DE/E}(\mu u)=u\mathrm{Tr}_{D/M}(\mu)=u\end{equation}
for every $u\in U$, which implies $U\subseteq\mathrm{Tr}_{DE/E}(V\cap DE)$. It follows that $V\subseteq DE$ as $\dim_{\mathbb F_q}U=\dim_{\mathbb F_q}V$, and the restriction of $\mathrm{Tr}_{DE/E}$ to $V$ is an $\mathbb F_q$-linear isomorphism to $U$. Let $S$ be its inverse. Then $S(u)=\lambda_uu$ for some $\lambda_u\in D$ by \eqref{DE}. Given arbitrary elements $u$ and $v$ of $U$ that are linearly independent over $M$, they must be linearly independent over $D$ since $D\cap E=M$. Comparing coefficients in $S(u+v)=S(u)+S(v)$ yields
\[\lambda_u=\lambda_{u+v}=\lambda_v.\]
As $\dim_MU\ge2$, this shows that $S(u)=\lambda u$ for a fixed $\lambda\in D$, where $\mathrm{Tr}_{D/M}(\lambda)=1$ since $\mathrm{Tr}_{DE/E}(S(u))=u$.

Conversely, suppose $V=\lambda U$ with $\mathrm{Tr}_{D/M}(\lambda)=1$. For $a\in M$ with $\mathrm{Tr}_{M/\mathbb F_q}(a)=1$, let $\delta=a\lambda$ so that $\delta u\in V$ for every $u\in U$ and $\mathrm{Tr}_{D/\mathbb F_q}(\delta)=1$.
\end{proof}

If $\ker A=\lambda\ker T$ for some $\lambda\in\mathbb F_{q^n}^*$, then $A(\lambda x)$ and $x+x^q+x^{q^2}$ have the same kernel. By Lemma \ref{kernel}, there exists an $\mathbb F_q$-linear automorphism $\ell$ of $\mathbb F_{q^n}$ with $\ell(A(\lambda x))=x+x^q+x^{q^2}$, for which
\[\ell(f_{A,L}(\lambda x))=x+x^q+x^{q^2}+\ell(L(\lambda^ex^e)).\]
Therefore, it suffices to consider $A(x)=x+x^q+x^{q^2}$.

\begin{theorem}\label{singular_rank_2}
Suppose that $3$ divides $n$, $A(x)=x+x^q+x^{q^2}$, and $\rank L=2$. Write
\[L(x)=\beta_1\mathrm{Tr}(\alpha_1x)+\beta_2\mathrm{Tr}(\alpha_2x),\]
where $\beta_1$ and $\beta_2$ form a basis of $\im L$. Then $f_{A,L}$ is a permutation polynomial of $\mathbb F_{q^n}$ if and only if $\frac nd$ is odd, $\im A$ is complementary to $\im L$ in $\mathbb F_{q^n}$, and one of the following conditions holds:
\begin{enumerate}
\item $3$ does not divide $k$ and $\alpha_1,\alpha_2$ span $\lambda\ker T$ for some $\lambda\in\mathbb F_{q^d}$ with $\mathrm{Tr}(\lambda)=1$;
\item $3$ divides $k$, $\alpha_1,\alpha_2\in\mathbb F_{q^d}$, and $1,\mathrm{Tr}_3(\alpha_1),\mathrm{Tr}_3(\alpha_2)$ are linearly independent over $\mathbb F_q$.
\end{enumerate}
\end{theorem}
\begin{proof}
Every $\mathbb F_q$-linear endomorphism of $\mathbb F_{q^n}$ of rank $2$ has the displayed form, with $\alpha_1$ and $\alpha_2$ spanning $\im L'$. It follows from Corollary \ref{necessity} that $\frac nd$ is necessarily odd. In addition, $\im L$ must be complementary to $\im A$ in $\mathbb F_{q^n}$ by Proposition \ref{minimal_rank}. Under these conditions, $f_{A,L}$ permutes $\mathbb F_{q^n}$ if and only if, for every nonzero $u\in\ker T$, there exists $\delta\in\mathbb F_{q^d}$ such that $\delta u^{-e}\in\im L'$ and $\mathrm{Tr}(\delta)\ne0$.

Suppose first that $3$ does not divide $k$. Then $\mathbb F_{q^d}\cap\mathbb F_{q^3}=\mathbb F_q$. As discussed earlier, the map that sends $u$ to $u^{-e}$ permutes $\ker T\setminus\{0\}$ as $\gcd\big(e,q^3-1\big)=1$. Lemma \ref{trace_intersection} is directly applied to $\ker T$ and $\im L'$ in this case.

Suppose now that $3$ divides $k$. Then $\ker T\subseteq\mathbb F_{q^3}\subseteq\mathbb F_{q^d}$ and $u^e=u^2$ for $u\in\ker T$. Noting that the square map permutes $\ker T$, we find that $f_{A,L}$ permutes $\mathbb F_{q^n}$ if and only if, for every nonzero $u\in\ker T$, there exists $v\in\im L'$ such that $uv\in\mathbb F_{q^d}$ and $\mathrm{Tr}(uv)\ne0$; in other words, the trace form of $\mathbb F_{q^n}/\mathbb F_q$ restricted to $\ker T\times(\im L'\cap\mathbb F_{q^d})$ has zero left radical. Since $\dim\ker T=\dim\im L'=2$, this holds if and only if $\im L'\subseteq\mathbb F_{q^d}$ and the restricted trace form has zero right radical. For $u\in\ker T$ and $v\in\mathbb F_{q^d}$, one has
\[\mathrm{Tr}(uv)=T(\mathrm{Tr}_3(uv))=T(u\mathrm{Tr}_3(v)).\]
The orthogonal complement of $\ker T$ in $\mathbb F_{q^3}$ is $\mathbb F_q$, so the desired result follows.
\end{proof}

Let $\ker A=\lambda\mathbb F_{q^r}$ for some $\lambda\in\mathbb F_{q^n}^*$. Since $A(\lambda x)$ and $x+x^{q^r}$ have the same kernel, we may take $A(x)=x+x^{q^r}$.

\begin{theorem}\label{subfield_kernel}
Let $r$ be a positive divisor of $n$ with $s=\gcd(k,r)$, $A(x)=x+x^{q^r}$, and $\rank L=r$. Then $f_{A,L}$ is a permutation polynomial of $\mathbb F_{q^n}$ if and only if $\frac nd$ is odd and one of the following conditions holds:
\begin{enumerate}
\item $r$ does not divide $k$, $L(x)=\ell(\mathrm{Tr}_r(\lambda x))$ for some $\lambda\in\mathbb F_{q^d}$ with $\mathrm{Tr}_s(\lambda)=1$ and some $\mathbb F_q$-linear map $\ell$ from $\mathbb F_{q^r}$ to $\mathbb F_{q^n}$, and $\mathrm{Tr}_r\circ\ell$ is an automorphism of $\mathbb F_{q^r}$.
\item $r$ divides $k$, $L(x)=\ell(\mathrm{Tr}_d(x))$ for some $\mathbb F_q$-linear map $\ell$ from $\mathbb F_{q^d}$ to $\mathbb F_{q^n}$, and $\mathrm{Tr}_r\circ\ell$ restricted to $\mathbb F_{q^r}$ is an automorphism of $\mathbb F_{q^r}$.
\end{enumerate}
\end{theorem}
\begin{proof}
We may suppose that $\frac nd$ is odd by Corollary \ref{necessity}. Since $s=\gcd(k,r)$ and $\frac rs$ divides $\frac nd$, the integer $\frac rs$ is odd. Then $\gcd(e,q^r-1)=1$ and, by Proposition \ref{minimal_rank}, $f_{A,L}$ permutes $\mathbb F_{q^n}$ if and only if $\ker\mathrm{Tr}_r$ is complementary to $\im L$ in $\mathbb F_{q^n}$, and, for every nonzero $u\in\mathbb F_{q^r}$, there exists $\delta\in\mathbb F_{q^d}$ such that $\delta u\in\im L'$ and $\mathrm{Tr}(\delta)\ne0$.

Suppose first that $r$ does not divide $k$. Then $\mathbb F_{q^r}\cap\mathbb F_{q^d}=\mathbb F_{q^s}$ with $\frac rs>1$. Since $n/d$ is odd, the restriction of $\mathrm{Tr}$ to $\mathbb F_{q^d}$ is the trace map of $\mathbb F_{q^d}/\mathbb F_q$. By Lemma \ref{trace_intersection} applied to $\mathbb F_{q^r}$ and $\im L'$, the condition on $\im L'$ is equivalent to
\[\im L'=\lambda\mathbb F_{q^r}\]
for some $\lambda\in\mathbb F_{q^d}$ with $\mathrm{Tr}_s(\lambda)=1$, in which case $\ker L=\lambda^{-1}\ker\mathrm{Tr}_r$. By Lemma \ref{kernel}, this holds if and only if $L(x)=\ell(\mathrm{Tr}_r(\lambda x))$ for some injective $\mathbb F_q$-linear map $\ell$ from $\mathbb F_{q^r}$ to $\mathbb F_{q^n}$. In this case, $\im L=\im\ell$ and $\im\ell$ is complementary to $\ker\mathrm{Tr}_r$ in $\mathbb F_{q^n}$ if and only if $\mathrm{Tr}_r\circ\ell$ is an automorphism of $\mathbb F_{q^r}$.

Suppose now that $r$ divides $k$. By a similar argument as in the proof of Theorem \ref{singular_rank_2}, the condition on $\im L'$ holds if and only if the trace form restricted to $\mathbb F_{q^r}\times(\im L'\cap\mathbb F_{q^d})$ has zero left radical; that is, $\im L'\subseteq\mathbb F_{q^d}$ and $\mathbb F_{q^r}\cap\ker L=\mathbb F_{q^r}\cap(\im L')^\perp=\{0\}$ since $\dim\im L'=r$. Here, $\im L'\subseteq\mathbb F_{q^d}$ if and only if $\ker\mathrm{Tr}_d\subseteq\ker L$ and thereby $L(x)=\ell(\mathrm{Tr}_d(x))$ for some $\mathbb F_q$-linear map $\ell$ from $\mathbb F_{q^d}$ to $\mathbb F_{q^n}$. Suppose that this is the case. Then $\ell$ is equal to the restriction of $L$ to $\mathbb F_{q^d}$ since $\frac nd$ is odd. Furthermore, $\mathbb F_{q^r}\cap\ker L=\{0\}$ if and only if $\ell$ (as well as $L$) restricted to $\mathbb F_{q^r}$ is injective; equivalently, $\ell$ induces an isomorphism from $\mathbb F_{q^r}$ to $\im L$ since $\rank L=r$. Also note that $\im L$ is complementary to $\ker\mathrm{Tr}_r$ if and only if $\mathrm{Tr}_r$ acts on $\im L$ as an isomorphism into $\mathbb F_{q^r}$. With these conditions together, it is necessary and sufficient that $\mathrm{Tr}_r\circ\ell$ induces an automorphism of $\mathbb F_{q^r}$.
\end{proof}

\begin{remark}
Fix $\theta\in\mathbb F_{q^n}$ with $\mathrm{Tr}_r(\theta)=1$. The $\mathbb F_q$-linear map $\ell$ in Theorem \ref{subfield_kernel} can be described explicitly as
\[\ell=\theta\varphi+\psi,\]
where
\begin{enumerate}
\item $\varphi$ is an $\mathbb F_q$-linear automorphism of $\mathbb F_{q^r}$ and $\psi$ is an $\mathbb F_q$-linear map from $\mathbb F_{q^r}$ to $\ker\mathrm{Tr}_r$, when $r$ does not divide $k$;
\item $\varphi$ is an $\mathbb F_q$-linear map from $\mathbb F_{q^d}$ to $\mathbb F_{q^r}$ whose restriction to $\mathbb F_{q^r}$ is an automorphism and $\psi$ is an $\mathbb F_q$-linear map from $\mathbb F_{q^d}$ to $\ker\mathrm{Tr}_r$, when $r$ divides $k$.
\end{enumerate}
Indeed, take $\varphi=\mathrm{Tr}_r\circ\ell$ and $\psi=\ell-\theta\varphi$.
\end{remark}

\begin{corollary}
Let $r$ be a positive divisor of $n$ and $\alpha\in\mathbb F_{q^n}$. Then
\[x+x^{q^r}+\alpha\mathrm{Tr}_r\Big(x^{q^k+1}\Big)\]
is a permutation polynomial of $\mathbb F_{q^n}$ if and only if both $\frac nr$ and $\frac nd$ are odd with $\mathrm{Tr}_r(\alpha)\ne0$.
\end{corollary}
\begin{proof}
If $\frac nr$ is even, then the polynomial takes the same value at $0$ and $1$. If $\mathrm{Tr}_r(\alpha)=0$, then its image is contained in $\ker\mathrm{Tr}_r$. Moreover, $\frac nd$ is necessarily odd by Corollary \ref{necessity}.

Conversely, suppose that these conditions hold. If $r$ does not divide $k$, then set $\lambda=1$ and $\ell(x)=\alpha x$ in Theorem \ref{subfield_kernel}, where $\mathrm{Tr}_s(\lambda)=1$ for $s=\gcd(k,r)$ since $\frac ns$ is odd. Otherwise, let $\ell(x)=\alpha\mathrm{Tr}_{\mathbb F_{q^d}/\mathbb F_{q^r}}(x)$, so that $\ell(\mathrm{Tr}_d(x))=\alpha\mathrm{Tr}_r(x)$, and $\ell(x)=\alpha x$ on $\mathbb F_{q^r}$ since $\frac dr$ is odd. In both cases, the restriction of $\mathrm{Tr}_r\circ\ell$ to $\mathbb F_{q^r}$ is multiplication by $\mathrm{Tr}_r(\alpha)$.
\end{proof}

To broaden the range of examples, we provide a construction where $\ker A$ is a subfield $\mathbb F_{q^d}$ with possibly $\operatorname{null}A<\rank L$.

\begin{theorem}\label{trace_constructions}
Let $r$ be a positive divisor of $n$. Suppose that $\frac nd$ is odd and $d$ divides $r$. For $\alpha\in\mathbb F_{q^d}^*$ and $\beta\in\mathbb F_{q^n}$, let
\[A(x)=x+x^{q^k}\quad\text{and}\quad L(x)=\alpha\mathrm{Tr}_r(x)+(\alpha+\beta)\mathrm{Tr}_d(x).\]
Then $f_{A,L}$ is a permutation polynomial of $\mathbb F_{q^n}$ if and only if $\mathrm{Tr}_d(\beta)\ne0$.
\end{theorem}
\begin{proof}
Note that $\frac nr$ and $\frac rd$ are both odd, so $\mathrm{Tr}_d(L(x))=\mathrm{Tr}_d(\beta)\mathrm{Tr}_d(x)$ and
\[\mathrm{Tr}_d(f_{A,L}(x))=\mathrm{Tr}_d(\beta)\mathrm{Tr}_d(x^e).\]
If $\mathrm{Tr}_d(\beta)=0$, then the image of $f_{A,L}$ lies in $\ker\mathrm{Tr}_d$, so we may assume $\mathrm{Tr}_d(\beta)\ne0$. Then $\mathrm{Tr}_d(x^e)=\frac{\mathrm{Tr}_d(f_{A,L}(x))}{\mathrm{Tr}_d(\beta)}$ and thus
\[f_{A,L}(x)=x+x^{q^k}+\alpha\mathrm{Tr}_r(x^e)+\frac{\alpha+\beta}{\mathrm{Tr}_d(\beta)}\mathrm{Tr}_d(f_{A,L}(x)).\]
Accordingly, it suffices to show that $x+x^{q^k}+\alpha\mathrm{Tr}_r(x^e)$, denoted by $g$, permutes $\mathbb F_{q^n}$.

Every element of $\mathbb F_{q^n}$ can be uniquely written as $u+v$ for some $u\in\ker\mathrm{Tr}_r$ and $v\in\mathbb F_{q^r}$. Then
\[\mathrm{Tr}_r((u+v)^e)=\mathrm{Tr}_r(u^e)+\mathrm{Tr}_r\Big(u^{q^k}\Big)v+\mathrm{Tr}_r(u)v^{q^k}+\mathrm{Tr}_r(v^e)=\mathrm{Tr}_r(u^e)+v^e,\]
so that
\[g(u+v)=\Big(u+u^{q^k}\Big)+\Big(\alpha\mathrm{Tr}_r(u^e)+v+v^{q^k}+\alpha v^e\Big),\]
where the first summand belongs to $\ker\mathrm{Tr}_r$ and the second belongs to $\mathbb F_{q^r}$. Every element of $\ker\mathrm{Tr}_r$ is equal to $u+u^{q^k}$ for some $u\in\ker\mathrm{Tr}_r$ because $\ker\mathrm{Tr}_r\cap\mathbb F_{q^d}=\{0\}$ and $x+x^{q^k}$ permutes $\ker\mathrm{Tr}_r$. Once $u$ is determined, $\alpha\mathrm{Tr}_r(u^e)+x+x^{q^k}+\alpha x^e$ also permutes $\mathbb F_{q^r}$, since
\[v+v^{q^k}+\alpha v^e=\alpha\big(v+\alpha^{-1}\big)^e+\alpha^{-1}\]
for $v\in\mathbb F_{q^r}$, where $\frac rd$ is odd and $\gcd(e,q^r-1)=1$. Hence, the polynomial $g$ indeed permutes $\mathbb F_{q^n}$.
\end{proof}

\section{Complete classification for the permutation polynomials in the case $k=1$}\label{complete}

In this section, we focus on the case $k=1$, where $e=q+1$ and $\pi(u)=u^{-e}$ for $u\in\mathbb F_{q^n}^*$ with $\pi(0)=0$. By Corollary \ref{existence_d1}, we first need to determine all subspaces $U$ of $\mathbb F_{q^n}$ for which $\pi(U)$ is a subspace of the same dimension. Recall that $T=\mathrm{Tr}_{\mathbb F_{q^3}/\mathbb F_q}$.

\begin{theorem}\label{subspace}
For an $r$-dimensional subspace $U$ of $\mathbb F_{q^n}$, $\pi(U)$ is also an $r$-dimensional subspace if and only if one of the following conditions holds:
\begin{enumerate}
\item $r=0$;
\item $3$ divides $n$ and $U=\lambda\ker T$ for some $\lambda\in\mathbb F_{q^n}^*$;
\item $r$ is an odd divisor of $n$ and $U=\lambda\mathbb F_{q^r}$ for some $\lambda\in\mathbb F_{q^n}^*$.
\end{enumerate}
\end{theorem}
\begin{proof}
The case $r\le1$ is trivial, and the sufficiency follows from Proposition \ref{example}. Suppose that $\pi(U)$ is an $r$-dimensional subspace of $\mathbb F_{q^n}$. Let
\[F(x)=\prod_{u\in U}(x+u)=\sum_{i=0}^ra_ix^{q^i}\quad\text{and}\quad G(x)=\prod_{v\in\pi(U)}(x+v)=\sum_{i=0}^rb_ix^{q^i},\]
where $a_0b_0\ne0$ and $a_r=b_r=1$. Write
\[F(x)=xL_0\Big(x^{q^2-1}\Big)+x^qL_1\Big(x^{q^2-1}\Big),\]
where
\[L_0(x)=\sum_{\substack{0\le i\le r\\i\text{ even}}}a_ix^{(q^i-1)/(q^2-1)}\quad\text{and}\quad L_1(x)=\sum_{\substack{0<i\le r\\i\text{ odd}}}a_ix^{(q^i-q)/(q^2-1)}.\]
For every nonzero $u\in U$,
\[L_0\Big(u^{q^2-1}\Big)+u^{q-1}L_1\Big(u^{q^2-1}\Big)=u^{-1}F(u)=0,\]
and thus
\[L_0\Big(\big(u^{q+1}\big)^{q-1}\Big)^{q+1}+\big(u^{q+1}\big)^{q-1}L_1\Big(\big(u^{q+1}\big)^{q-1}\Big)^{q+1}=0.\]
Since $|\pi(U)|=|U|$, the elements $u^{q+1}$ for nonzero $u\in U$ are distinct. Both
\[L_0\big(x^{q-1}\big)^{q+1}+x^{q-1}L_1\big(x^{q-1}\big)^{q+1}\]
and
\[b_0^{-1}x^{q^r}G\big(x^{-1}\big)=b_0^{-1}\sum_{i=0}^rb_ix^{q^r-q^i}\]
are monic polynomials of degree $q^r-1$ vanishing at these elements, so they are equal. Consequently, we obtain
\begin{equation}\label{L_0}L_0(x)^{q+1}+xL_1(x)^{q+1}=b_0^{-1}\sum_{i=0}^rb_ix^{(q^r-q^i)/(q-1)}.\end{equation}

Suppose that $r=2$. Then $L_0(x)=a_0+x$, $L_1(x)=a_1$, and \eqref{L_0} becomes
\[a_0^{q+1}+\big(a_0^q+a_1^{q+1}\big)x+a_0x^q+x^{q+1}=b_0^{-1}\big(b_0x^{q+1}+b_1x^q+1\big).\]
The coefficient of $x$ on the left side vanishes, so $a_1^{q+1}=a_0^q\ne0$. For a basis $\beta_1,\beta_2$ of $U$ over $\mathbb F_q$, it is easy to see that
\[F(x)=\begin{vmatrix}\beta_1&\beta_1^q\\\beta_2&\beta_2^q\end{vmatrix}^{-1}\begin{vmatrix}\beta_1&\beta_1^q&\beta_1^{q^2}\\\beta_2&\beta_2^q&\beta_2^{q^2}\\x&x^q&x^{q^2}\end{vmatrix}.\]
Then $a_0$ is a $(q-1)$th power in $\mathbb F_{q^n}^*$, and so is $a_1$ since $\gcd(q-1,q+1)=1$. Take $\lambda\in\mathbb F_{q^n}^*$ such that $a_1=\lambda^{q^2-q}$, and accordingly $a_0=\lambda^{q^2-1}$, so that
\[F(\lambda x)=\lambda^{q^2}\Big(x+x^q+x^{q^2}\Big).\]
It is now clear that $\lambda\ker T=U\subseteq\mathbb F_{q^n}$, where $\ker T$ contains an element of $\mathbb F_{q^3}\setminus\mathbb F_q$. Then $\mathbb F_{q^3}\subseteq\mathbb F_{q^n}$ and $3$ divides $n$.

Next, suppose $r\ge3$. Every nonconstant term of $L_0$ has exponent congruent to $1$ modulo $q$, whereas every term of $L_1$ has exponent divisible by $q$. Examining the terms whose exponents are divisible by $q$ on both sides of \eqref{L_0}, we get
\[a_0L_0(x)^q=b_0^{-1}\sum_{i=1}^rb_ix^{(q^r-q^i)/(q-1)}.\]
The nonconstant terms on the left side have exponents of the form $q+q^3+\dots+q^{i-1}$ for even $i$ with $1\le i\le r$, whereas those on the right side are $q^i+q^{i+1}+\cdots+q^{r-1}$ for $1\le i<r$. These exponents are distinct when $r\ge3$, by uniqueness of expansions in base $q$. As $a_0\ne0$, comparing the coefficients we find that $a_0^{q+1}=b_0^{-1}$, $a_i=0$ for every positive even $i$, and $b_i=0$ for $1\le i<r$. In particular, $r$ is odd since $a_r=1$. It turns out that $L_0(x)=a_0$ and
\[xL_1(x)^{q+1}=x^{(q^r-1)/(q-1)}\]
by \eqref{L_0}. Then $L_1(x)=x^{(q^r-q)/(q^2-1)}$ and
\[F(x)=a_0x+x^{q^r}.\]
Choose some nonzero $\lambda\in U$ with $a_0=\lambda^{q^r-1}$, so that
\[F(\lambda x)=\lambda^{q^r}\big(x+x^{q^r}\big).\]
Hence, $U=\lambda\mathbb F_{q^r}$ and necessarily $r$ divides $n$.
\end{proof}

\begin{remark}
One can check that this theorem gives an answer to \cite[Problem 3.7]{chase2022construction} in the case $k=1$.
\end{remark}

The trace form of $\mathbb F_{q^n}/\mathbb F_q$ is nondegenerate, so every bilinear form $B$ of $\mathbb F_{q^n}/\mathbb F_q$ can be defined by an $\mathbb F_q$-linear endomorphism $\ell$ of $\mathbb F_{q^n}$, as
\[B(u,v)=\mathrm{Tr}(\ell(u)v)\]
for $u,v\in\mathbb F_{q^n}$. Its left radical is $\ker\ell$.

\begin{lemma}\label{bilinear}
Let $B$ be a bilinear form of $\mathbb F_{q^n}/\mathbb F_q$ with $n\ge2$. Then $B(u,u^{-e})=0$ for some $u\in\mathbb F_{q^n}^*$. Moreover, when $q\ne2$ or $n\ne4$, $B(u,u^{-e})=0$ for every $u\in\mathbb F_{q^n}^*$ if and only if
\[B(u,v)=\mathrm{Tr}\big((c^qu+cu^q)v\big)\]
for some $c\in\mathbb F_{q^n}$. In this case, its left radical has dimension $n$ if $c=0$, and dimension $1$ if $c\ne0$.
\end{lemma}
\begin{proof}
Let $B(u,v)=\mathrm{Tr}(\ell(u)v)$ for $u,v\in\mathbb F_{q^n}$, where $\ell(x)=\sum_{i=0}^{n-1}a_ix^{q^i}$, an $\mathbb F_q$-linear endomorphism of $\mathbb F_{q^n}$. Consider
\begin{equation}\label{Tr}\mathrm{Tr}\Big(\ell(x)x^{q^2+q^3+\dots+q^{n-1}}\Big),\end{equation}
which takes value
\[u^{(q^n-1)/(q-1)}B(u,u^{-e}),\]
at $u\in\mathbb F_{q^n}^*$. With respect to a basis of $\mathbb F_{q^n}/\mathbb F_q$, the polynomial \eqref{Tr} can be written as a polynomial in $n$ variables over $\mathbb F_q$ of total degree at most $n-1$. It has a root $0$, while the number of its roots is even, according to the Chevalley--Warning theorem. Therefore, the polynomial has a nonzero root $u$ in $\mathbb F_{q^n}$, for which $B(u,u^{-e})=0$.

For the second assertion, assume that $q\ne2$ or $n\ne4$. Observe that
\begin{equation}\label{Tr_ell}\mathrm{Tr}(\ell(u)u^{-e})=\mathrm{Tr}\Bigg(\Big(a_0^{q^{n-1}}+a_1\Big)u^{-1}+\sum_{i=2}^{n-1}a_iu^{q^i-q-1}\Bigg)\end{equation}
for $u\in\mathbb F_{q^n}^*$. We claim that the exponents $-q^j$ and $\big(q^i-q-1\big)q^j$ for $2\le i<n$ and $0\le j<n$ are distinct modulo $q^n-1$. Consider the orbits of $-1$ and $q^i-q-1$ under the cyclic group generated by multiplication by $q$ modulo $q^n-1$. Each exponent can be expressed as an $n$-tuple of digits in base $q$ modulo $q^n-1$, where multiplication by $q$ cyclically shifts the digits. The exponent $-1$ is represented by $q^n-2$ and its digit sum is $n(q-1)-1$, whereas that of $q^i-q-1$ is $i(q-1)-1$. Therefore, those orbits are pairwise disjoint.

It remains to determine the length of each orbit. If $q>2$, then each representative has exactly one digit equal to $q-2$, so its orbit has length $n$. Suppose that $q=2$ and $n\ne4$. The representative $2^n-2$ has a single digit $0$, and the representative for $q^2-q-1$ has a single digit $1$ when $n\ge3$. For $3\le i<n$, $q^i-q-1$ is written in base $2$ as
\[\underbrace{0\cdots0}_{n-i\text{ times}}\underbrace{1\cdots1}_{i-2\text{ times}}01.\]
It is preserved by a nontrivial cyclic shift only if $i=3$ and $n=4$. This proves the claim.

Reducing the exponents in \eqref{Tr_ell} modulo $q^n-1$ gives a polynomial of degree less than $q^n-1$. It vanishes at every nonzero element of $\mathbb F_{q^n}$ if and only if it is the zero polynomial; that is,
\[a_1=a_0^{q^{n-1}}\quad\text{and}\quad a_2=\cdots=a_{n-1}=0.\]
Finally, for $\ell(x)=c^qx+cx^q$, the left radical of $B$ is $\ker\ell$, which is $\mathbb F_{q^n}$ if $c=0$, and $c\mathbb F_q$ otherwise.
\end{proof}

\begin{theorem}\label{classification}
With $A$ fixed, if there exists an $\mathbb F_q$-linear endomorphism $L$ of $\mathbb F_{q^n}$ of positive rank $r$ such that $f_{A,L}$ is a permutation polynomial of $\mathbb F_{q^n}$, then one of the following conditions holds:
\begin{enumerate}
\item\label{A0_r1}$\operatorname{null}A=0$, $r=1$, and $n$ is even;
\item\label{A0_r2}$\operatorname{null}A=0$, $r=2$, and $3$ divides $n$;
\item\label{A2_r2}$\ker A=\lambda\ker T$ for some $\lambda\in\mathbb F_{q^n}^*$, $r=2$, and $3$ divides $n$ with $n$ odd;
\item\label{A_r} $\ker A=\lambda\mathbb F_q$ or $\ker A=\lambda\mathbb F_{q^r}$ for some $\lambda\in\mathbb F_{q^n}^*$, and $r$ is an odd divisor of $n$ with $n$ odd.
\end{enumerate}
\end{theorem}
\begin{proof}
By Corollary \ref{existence_d1}, assume that there exists an $r$-dimensional subspace $U$ of $\mathbb F_{q^n}$ such that $\pi(U)$ is also an $r$-dimensional subspace, and there is an $\mathbb F_q$-bilinear map $B$ from $U\times\pi(U)$ to $\mathbb F_q$ with left radical $\ker A$ satisfying
\begin{equation}\label{B}\begin{cases}B(u,u^{-e})\ne0&\text{when }n\text{ is even,}\\B(u,u^{-e})=0&\text{when }n\text{ is odd,}\end{cases}\end{equation}
for every nonzero $u\in U$. In addition, it follows from Corollary \ref{necessity} that $n$ is odd whenever $\operatorname{null}A>0$.

Suppose first that $r=1$. Then $U=\lambda\mathbb F_q$ for some $\lambda\in\mathbb F_{q^n}^*$, and accordingly $\pi(U)=\lambda^{-e}\mathbb F_q$. It follows that
\[B(\lambda u,\lambda^{-e}v)=B(\lambda,\lambda^{-e})uv\]
for all $u,v\in\mathbb F_q$. If $\operatorname{null}A=0$, then $B$ has zero left radical and thus $B(\lambda,\lambda^{-e})\ne0$; the condition \eqref{B} implies that $n$ is even. If $\operatorname{null}A=1$, then $\ker A=U=\lambda\mathbb F_q$ and $B$ is zero, which forces $n$ to be odd. This corresponds to the condition \ref{A_r}.

Suppose that $r=2$. Theorem \ref{subspace} asserts that $3$ divides $n$ and $U=\lambda\ker T$ for some $\lambda\in\mathbb F_{q^n}^*$. Moreover, we have either $\operatorname{null}A=0$ or $n$ is odd. If $\operatorname{null}A>0$ and $n$ is odd, then $\operatorname{null}A\ne1$ by Proposition \ref{condition_odd}, in which case $\operatorname{null}A=2$ and $\ker A=U$.

Suppose $r\ge3$. Then $r$ is odd and divides $n$ with $U=\lambda\mathbb F_{q^r}$ for some $\lambda\in\mathbb F_{q^n}^*$. Clearly, $B$ induces a bilinear form of $\mathbb F_{q^r}/\mathbb F_q$ whose left radical has dimension $\operatorname{null}A$. Combined with \eqref{B}, the preceding lemma shows that $n$ is odd, and $\operatorname{null}A$ is either $1$ or $r$. In the latter case, $\ker A=U=\lambda\mathbb F_{q^r}$.
\end{proof}

We now determine $A$ and $L$ explicitly for $f_{A,L}$ to be a permutation polynomial of $\mathbb F_{q^n}$. By Theorem \ref{classification} and Lemma \ref{kernel}, we may assume that $A$ has one of the following forms:
\begin{enumerate}
\item $x$;
\item $x+x^q+x^{q^2}$;
\item $x+x^{q^r}$ for some odd divisor $r$ of $n$.
\end{enumerate}

When $\operatorname{null}A=0$, we have $\mathcal W=\im L$ and $\im L'=\pi(\im L)$. The case \ref{A0_r1} in Theorem \ref{classification} is already covered by Theorem \ref{rank_1}. For the case \ref{A0_r2}, it is necessary that $\im L=\lambda\ker T$ for some $\lambda\in\mathbb F_{q^n}^*$ by Theorem \ref{subspace}, and then $\im L'=\lambda^{-e}\ker T$ with $\ker L=(\lambda^{-e}\ker T)^\perp$; hence, by Lemma \ref{kernel}, $L$ must have the form given in Theorem \ref{rank_2}, where all such permutation polynomials have been characterized.

When $\operatorname{null}A=\rank L>0$, we have $\mathcal W=\ker A$ and $\im L'=\pi(\ker A)$. A characterization for the case (\ref{A2_r2}) is shown in Theorem \ref{singular_rank_2}, while the subcase $\ker A=\mathbb F_{q^r}$ in \ref{A_r} corresponds to Theorem \ref{subfield_kernel}.

What remains is the case \ref{A_r} where $\operatorname{null}A=1$ and $r$ is an arbitrary odd divisor of $n$. This is addressed as follows.

\begin{theorem}
Let $A(x)=x+x^q$ with $k=1$. Then $f_{A,L}$ is a permutation polynomial of $\mathbb F_{q^n}$ if and only if $n$ is odd and
\[L(x)=\alpha\mathrm{Tr}_r(x)+(\alpha+\beta)\mathrm{Tr}(x)\]
for some positive odd divisor $r$ of $n$, $\alpha\in\mathbb F_q^*$, and $\beta\in\mathbb F_{q^n}$ with $\mathrm{Tr}(\beta)\ne0$.
\end{theorem}
\begin{proof}
The sufficiency follows directly from Theorem \ref{trace_constructions}. Conversely, suppose that $f_{A,L}$ permutes $\mathbb F_{q^n}$. Then $n$ is odd and $\mathcal W_{A,L}=\lambda\mathbb F_{q^r}$ with $\im L'=\lambda^{-e}\mathbb F_{q^r}$ for some $\lambda\in\mathbb F_{q^n}^*$ and some odd divisor $r$ of $n$, by Theorem \ref{condition_d1}, Theorem \ref{subspace}, and Theorem \ref{classification}. Since $1\in\ker A\subseteq\mathcal W_{A,L}$, we have
\[\mathcal W_{A,L}=\im L'=\mathbb F_{q^r},\]
and then $\ker L=\ker\mathrm{Tr}_r$, which allows us to write $L=\ell\circ\mathrm{Tr}_r$ for an $\mathbb F_q$-linear isomorphism $\ell$ from $\mathbb F_{q^r}$ to $\im L$.

If $r=1$, then $L(x)=\beta\mathrm{Tr}(x)$ for some $\beta\in\mathbb F_{q^n}$ with $\mathrm{Tr}(\beta)\ne0$. Suppose that $r\ge3$. Choose $\gamma_u\in\mathbb F_{q^n}$ such that $A(u)=L(\gamma_u)$, so that $\ell^{-1}(u+u^q)=\mathrm{Tr}_r(\gamma_u)$ and
\[\mathcal B_{A,L}(u,v)=\mathrm{Tr}(\gamma_uv)=\mathrm{Tr}_{\mathbb F_{q^r}/\mathbb F_q}\big(\ell^{-1}(u+u^q)v\big)\]
for all $u,v\in\mathbb F_{q^r}$. Here, $\mathcal B_{A,L}$ is a bilinear form of $\mathbb F_{q^r}/\mathbb F_q$ whose left radical is $\mathbb F_q$, and $\mathcal B_{A,L}(u,u^{-e})=0$ for every $u\in\mathbb F_{q^r}^*$. By Lemma \ref{bilinear}, there exists $c\in\mathbb F_{q^r}^*$ such that
\[\ell^{-1}(u+u^q)=c^qu+cu^q.\]
Taking $u=1$ gives $c^q=c$, so $c\in\mathbb F_q^*$. With $\alpha=c^{-1}$, it follows that
\[\ell(u)=\alpha u\]
for every $u\in\ker\mathrm{Tr}_{\mathbb F_{q^r}/\mathbb F_q}$. Set $\beta=\ell(1)$, and, since $r$ is odd, write an arbitrary element of $\mathbb F_{q^r}$ as $u+v$ for $u\in\ker\mathrm{Tr}_{\mathbb F_{q^r}/\mathbb F_q}$ and $v\in\mathbb F_q$. In this setting, one has
\[\ell(u+v)=\alpha u+\beta v=\alpha(u+v)+(\alpha+\beta)v=\alpha(u+v)+(\alpha+\beta)\mathrm{Tr}_{\mathbb F_{q^r}/\mathbb F_q}(u+v).\]
It turns out that
\[L(x)=\ell(\mathrm{Tr}_r(x))=\alpha\mathrm{Tr}_r(x)+(\alpha+\beta)\mathrm{Tr}_{\mathbb F_{q^r}/\mathbb F_q}(\mathrm{Tr}_r(x))=\alpha\mathrm{Tr}_r(x)+(\alpha+\beta)\mathrm{Tr}(x),\]
with $\mathrm{Tr}(\beta)\ne0$ by Theorem \ref{trace_constructions}.
\end{proof}

Together these results determine all nonzero $A$ and $L$ for which $A(x)+L\big(x^{q+1}\big)$ permutes $\mathbb F_{q^n}$.

\bibliographystyle{abbrv}
\bibliography{references}

\end{document}